\documentclass[11pt,a4paper]{article}
\usepackage[T1]{fontenc}
\usepackage{lmodern}
\usepackage[margin=1in]{geometry}
\usepackage{amsmath,amssymb,amsthm}
\usepackage{microtype}
\usepackage{enumitem}
\usepackage{cite}
\usepackage[hidelinks]{hyperref}
\hypersetup{pdftitle={Variance Reduction Note 8: The Convergence of SDCA},pdfauthor={Kamran Fareed and Alina Lodhi}}
\newtheorem{assumption}{Assumption}
\newtheorem{lemma}{Lemma}
\newtheorem{theorem}{Theorem}
\newcommand{\E}{\mathbb{E}}
\newcommand{\R}{\mathbb{R}}
\newcommand{\norm}[1]{\left\|#1\right\|}

\setlist[itemize]{leftmargin=1.4em,itemsep=2pt,topsep=4pt,parsep=0pt}
\title{Variance Reduction Note 8: The Convergence of SDCA}
\author{Kamran Fareed \qquad Alina Lodhi\\
University of Agriculture Faisalabad\\
{\small kamrafareed96@gmail.com \qquad xieyunqi27@gmail.com}}
\date{}

\begin{document}
\maketitle
\vspace{-2em}
\begin{abstract}
Stochastic dual coordinate ascent (SDCA) maintains one coefficient
per observation and recovers a primal predictor from their weighted
sum. For smooth convex losses and quadratic regularization, we
derive the dual objective, the exact one-coordinate update, and an
observable certificate for the current predictor. The expected gain
from one uniform coordinate controls the entire primal-dual gap.
This gives a geometric rate for dual suboptimality and explicit
last-iterate guarantees for the predictor and its certificate.
A ridge regression example shows that a coordinate maximization can improve the dual objective
while increasing the observed gap. We count coordinate solves and
full certificate evaluations separately.
\end{abstract}

\section{A dual coefficient for each observation}
Given feature vectors $x_1,\ldots,x_n\in\R^d$, consider
\begin{equation}\label{eq:primal}
  \min_{w\in\R^d} P(w)
  :=\frac1n\sum_{i=1}^n\phi_i(x_i^\top w)
    +\frac{\lambda}{2}\norm{w}^2 .
\end{equation}
The response associated with observation $i$ is included in its
scalar loss $\phi_i$. We follow the analysis of stochastic dual
coordinate ascent by Shalev-Shwartz and Zhang \cite{sdca2013}.
In Note~6, SAGA \cite{saga2014} stored one past loss derivative per
observation in this model. Multiplying that derivative by $x_i$
recovered an entry in a gradient table. SDCA also stores one scalar
per observation. Here each scalar is a variable in a maximization
problem. Changing one coefficient moves the predictor immediately.
Taken together, the coefficients give a lower bound on the optimum
of \eqref{eq:primal} that the solver can compute at any iterate.

\begin{assumption}\label{ass:smooth}
The losses $\phi_i:\R\to\R$ are convex and differentiable, and their
derivatives are $1/\gamma$-Lipschitz for some $\gamma>0$. The
regularization parameter satisfies $\lambda>0$. Fix $R>0$ such
that $\norm{x_i}\leq R$ for every $i$. All norms are Euclidean.
\end{assumption}
The quadratic penalty makes $P$ strongly convex. In particular it
has a unique minimizer $w_\star$, since the first-order affine lower
bounds for the losses give a coercive quadratic lower bound for $P$.
Write $P_\star=P(w_\star)$. Throughout the note the dual variables
use the sign convention $-\alpha_i$ for the argument of the Fenchel
conjugate
$\phi_i^*(u)=\sup_{z\in\R}\{uz-\phi_i(z)\}$. The supremum can be
infinite. A coefficient vector is feasible when all the numbers
$\phi_i^*(-\alpha_i)$ are finite.

\paragraph{Recovering the primal variable.}
Fenchel's inequality gives
$\phi_i(x_i^\top w)\geq-\alpha_i x_i^\top w-\phi_i^*(-\alpha_i)$.
Insert these $n$ bounds into \eqref{eq:primal} and minimize the
resulting quadratic over $w$. Its minimizer and minimum are
\begin{equation}\label{eq:dual}
 w(\alpha)=\frac1{\lambda n}\sum_{i=1}^n\alpha_i x_i,\qquad
 D(\alpha)=-\frac1n\sum_{i=1}^n\phi_i^*(-\alpha_i)
                 -\frac{\lambda}{2}\norm{w(\alpha)}^2 .
\end{equation}
Thus $D(\alpha)\leq P_\star$ for every feasible $\alpha$. To see that
the bound can be attained, take
$\alpha_i^\star=-\phi_i'(x_i^\top w_\star)$. The condition
$\nabla P(w_\star)=0$ gives $w(\alpha^\star)=w_\star$, and equality
in each Fenchel inequality gives $D(\alpha^\star)=P_\star$. We can
therefore maximize $D$ and use \eqref{eq:dual} to recover a solution
of the original problem.

\paragraph{An observable gap.}
For a feasible $\alpha$, put $w=w(\alpha)$ and $z_i=x_i^\top w$.
Define the residual for observation $i$ by
\begin{equation}\label{eq:gap}
 G_i(\alpha)=\phi_i(z_i)+\phi_i^*(-\alpha_i)+\alpha_i z_i,
 \qquad
 G(\alpha)=\frac1n\sum_{i=1}^n G_i(\alpha)=P(w)-D(\alpha).
\end{equation}
Indeed, the average cross term equals $\lambda\norm{w}^2$ by
\eqref{eq:dual}. Each $G_i$ is nonnegative and vanishes exactly
when $-\alpha_i=\phi_i'(z_i)$. In particular, checking that
$G(\alpha)\leq\tau$ certifies both $P(w)-P_\star\leq\tau$ and
$P_\star-D(\alpha)\leq\tau$ for this particular iterate. The
separate suboptimalities contain the unknown $P_\star$. Their sum
is available from the data.

\section{Exact coordinate maximization}
Choose a feasible deterministic $\alpha^0$ and set
$w^0=w(\alpha^0)$. Zero initialization is available if
$\phi_i^*(0)<\infty$ for all $i$. A choice that is always feasible
under Assumption~\ref{ass:smooth} is
$\alpha_i^0=-\phi_i'(0)$, by equality in Fenchel's inequality at
zero. At iteration $t$, select $i=i_t$ uniformly and independently
of the history through $(\alpha^t,w^t)$. Write $a=\alpha_i^t$,
$z=x_i^\top w^t$, and $b_i=\norm{x_i}^2/(\lambda n)$. Holding all
other coefficients fixed gives the scalar problem
\begin{align}
 d_t&=\arg\max_{d\in\R}
       \left\{-\phi_i^*(-a-d)-zd-\frac{b_i}{2}d^2\right\},
       \label{eq:subproblem}\\
 \alpha^{t+1}&=\alpha^t+d_t e_i,\qquad
 w^{t+1}=w^t+\frac{d_t}{\lambda n}x_i .\label{eq:update}
\end{align}
Here $e_i$ denotes the $i$th coordinate vector in $\R^n$.
Multiplying the change in $D$ by $n$ gives exactly the objective
in \eqref{eq:subproblem} plus the constant $\phi_i^*(-a)$.
Consequently $d=0$ is feasible and the attained dual value can
only increase. The conjugate is closed and $\gamma$-strongly
convex on its effective domain, so the scalar maximizer exists and
is unique even for $x_i=0$. A justification of this curvature
property is given in Section~3.

There is an equivalent way to read the update. Scalar optimality
gives $z+b_i d_t\in\partial\phi_i^*(-a-d_t)$, where $\partial$
denotes the convex subdifferential. By conjugacy this means
\begin{equation}\label{eq:matched}
 -\alpha_i^{t+1}=\phi_i'(x_i^\top w^{t+1}) .
\end{equation}
The coefficient agrees with the derivative at the \emph{new}
prediction. SAGA would store the derivative it evaluated before
moving its iterate. Equation~\eqref{eq:matched} explains why SDCA
may need a scalar solve even when a loss derivative is inexpensive.
It also gives $G_i(\alpha^{t+1})=0$. Other residuals can change
because the same $w^{t+1}$ enters all predictions.

\subsection*{Ridge regression and the observed certificate}
For $\phi_i(z)=(z-y_i)^2/2$, completing the square gives
$\phi_i^*(u)=y_i u+u^2/2$ and we may take $\gamma=1$.
Let $r_i=y_i-x_i^\top w-\alpha_i$ at a current feasible pair.
Equations~\eqref{eq:gap} and \eqref{eq:subproblem} specialize to
\begin{equation}\label{eq:ridge}
 G(\alpha)=\frac{1}{2n}\sum_{j=1}^n r_j^2,\qquad
 d=\frac{r_i}{1+b_i},\qquad
 D(\alpha+d e_i)-D(\alpha)=\frac{r_i^2}{2n(1+b_i)} .
\end{equation}
The numerator of the update measures the discrepancy between the
current response residual and the stored coefficient. Its denominator
accounts for the movement of the prediction while the coefficient
is being updated. For another observation $j\ne i$, the new
discrepancy is $r_j-(x_j^\top x_i)d/(\lambda n)$. Thus overlapping
feature directions couple the residuals even though only one
coefficient changes.

For a concrete trajectory, take $n=3$, $\lambda=1$,
$x_1=(1,0)^\top$, $x_2=(1,1)^\top$, $x_3=(0,1)^\top$, and
$(y_1,y_2,y_3)=(2,1,-4)$. Start at $\alpha^0=0$ and consider
draws $1$ then $2$. The first draw gives $d_0=3/2$,
$w^1=(1/2,0)^\top$, and residuals $(0,1/2,-4)$. On the second draw
$b_2=2/3$, so $d_1=3/10$ and $w^2=(3/5,1/10)^\top$. The residuals
become $(-1/10,0,-41/10)$. By \eqref{eq:ridge},
\[
  D(\alpha^2)-D(\alpha^1)=\frac1{40},\qquad
  G(\alpha^1)=\frac{65}{24},\qquad G(\alpha^2)=\frac{841}{300}.
\]
The second update raises the dual value and also raises the
certificate. Observation 2 is fitted in the sense of
\eqref{eq:matched}, while the prediction for observation 3 moves
farther from the value consistent with its coefficient. This is why
the convergence proof starts with dual improvement.

\section{Expected ascent and last-iterate accuracy}
Let $\E_t$ denote expectation conditional on the history before
$i_t$ is drawn. Fix a current $\alpha=\alpha^t$ and $w=w^t$. For each
possible choice $i$ define $u_i=-\phi_i'(x_i^\top w)$. This is the
coefficient that would match the derivative if the predictor
were held fixed. We can lower bound the exact improvement by testing
a fraction $s$ of the move from $\alpha_i$ toward $u_i$.

\begin{lemma}[Progress from one coordinate]\label{lem:gain}
Let $K=R^2/(\lambda\gamma)$, $M=n+K$, and
$s=n/M$. Under Assumption~\ref{ass:smooth}, exact SDCA satisfies
\begin{equation}\label{eq:gain}
 \E_t\!\left[D(\alpha^{t+1})-D(\alpha^t)\right]
 \geq \frac{1}{M}\,G(\alpha^t).
\end{equation}
\end{lemma}
\begin{proof}
We first record the conjugate inequality used in the comparison.
For a scalar $v$ and any $z$, smoothness upper bounds $\phi_i(z+h)$
by $\phi_i(z)+\phi_i'(z)h+h^2/(2\gamma)$. Maximizing the resulting
lower bound on $v(z+h)-\phi_i(z+h)$ over $h$ gives
\[
 \phi_i^*(v)\geq vz-\phi_i(z)
                  +\frac{\gamma}{2}\bigl(v-\phi_i'(z)\bigr)^2 .
\]
Apply this inequality to two feasible arguments $v_0,v_1$ with
weights $1-s,s$. Their weighted square is the square at their
weighted mean plus $s(1-s)(v_1-v_0)^2$. Dropping the first square
and taking the supremum over $z$ gives
\[
 (1-s)\phi_i^*(v_0)+s\phi_i^*(v_1)
 \geq \phi_i^*((1-s)v_0+sv_1)
       +\frac{\gamma s(1-s)}2(v_1-v_0)^2 .
\]
For the selected $i$, use this bound with $v_0=-\alpha_i$,
$v_1=-u_i$ and test the feasible increment $d=s(u_i-\alpha_i)$
in \eqref{eq:subproblem}. Since
$\phi_i^*(-u_i)=-u_i z-\phi_i(z)$ at $z=x_i^\top w$, we obtain
\[
 n\big[D(\alpha^{t+1})-D(\alpha)\big]\geq
 sG_i(\alpha)
 +\frac{s}{2}\big[\gamma(1-s)-b_i s\big](u_i-\alpha_i)^2 .
\]
The choice of $s$ gives $\gamma(1-s)=sR^2/(\lambda n)\geq s b_i$.
Discard the nonnegative square and average the first term over the
uniform choice of $i$. Equation~\eqref{eq:gap} and $s/n=1/M$ give
\eqref{eq:gain}.
\end{proof}

\begin{theorem}[Dual error and the current certificate]\label{thm:rate}
Write $\Delta_t=P_\star-D(\alpha^t)$. For each integer $T\geq0$,
\begin{align}
 \E\Delta_T &\leq (1-1/M)^T\Delta_0,\label{eq:dualrate}\\
 \E\big[P(w^T)-P_\star\big] &\leq \E G(\alpha^T)
           \leq M(1-1/M)^T\Delta_0 .\label{eq:gaprate}
\end{align}
\end{theorem}
\begin{proof}
The decomposition $G(\alpha^t)=P(w^t)-P_\star+\Delta_t$ implies
$G(\alpha^t)\geq\Delta_t$. Subtracting \eqref{eq:gain} from
$\Delta_t$ yields $\E_t\Delta_{t+1}\leq(1-1/M)\Delta_t$.
Iteration gives \eqref{eq:dualrate}. Every possible increase of $D$
is at most $\Delta_t$, since $D$ is bounded above by $P_\star$.
Combining this upper bound with \eqref{eq:gain} yields the
pointwise comparison $G(\alpha^t)\leq M\Delta_t$. This comparison
uses the available improvement at the current state and holds before
the next coordinate is drawn. Applying it at time $T$ and using
\eqref{eq:dualrate} proves \eqref{eq:gaprate}.
\end{proof}

\paragraph{Fluctuations of the primal update.}
The dependence of the step on the random index also disappears near
optimality. The scalar objective in \eqref{eq:subproblem} is
$(\gamma+b_i)$-strongly concave. Its gain from $0$ to its maximizer
$d_t$ is therefore at least $(\gamma+b_i)d_t^2/2$. Restoring the
factor $1/n$ from the dual objective gives
\[
 \norm{w^{t+1}-w^t}^2=\frac{b_i d_t^2}{\lambda n}
 \leq\frac{2}{\lambda}\big[D(\alpha^{t+1})-D(\alpha^t)\big]
 \leq\frac{2}{\lambda}\Delta_t .
\]
Thus \eqref{eq:dualrate} controls the mean square of the sampled
primal displacement and hence its expected conditional variance.
At a dual optimum every coordinate increment is zero, even if some
of the individual gradients $\phi_i'(x_i^\top w_\star)x_i$ are
nonzero. The mechanism here is exact coordinate optimality.

\paragraph{Stopping and accounting for work.}
If an upper bound $B_0\geq\Delta_0$ is available, for example
$B_0=G(\alpha^0)$, then for $0<\tau<MB_0$ it suffices to take
\begin{equation}\label{eq:work}
 T=\left\lceil M\log\frac{MB_0}{\tau}\right\rceil
 \quad\Longrightarrow\quad \E G(\alpha^T)\leq\tau .
\end{equation}
This follows from $1-1/M\leq e^{-1/M}$. If $\tau\geq MB_0$ the
initial point already suffices for this bound. For dual suboptimality
alone the numerator inside the logarithm is $B_0$. The factor $M$
in the certificate bound comes from converting dual error to the
current gap. The output here is the predictor recovered from
$\alpha^T$ after exactly $T$ draws. Strong convexity further gives
$\E\norm{w^T-w_\star}^2\leq 2\E G(\alpha^T)/\lambda$.

The count in \eqref{eq:work} is a count of coordinate maximizations.
With the feature norms precomputed, one step uses one feature inner
product, one scalar solve, and one scaled feature-vector update.
For ridge regression \eqref{eq:ridge} solves the scalar problem in
constant arithmetic work. For a general loss its solution cost
depends on the available one-dimensional solver, and the theorem
assumes exact maximization. The persistent variables are $n$
coefficients and a $d$-vector in addition to the data. Caching the
feature norms uses another $n$ scalars. Initializing from the derivatives
at zero and forming $w^0$ takes one pass. Zero coefficients and
$w^0=0$ avoid that sum when this initialization is feasible.

Computing the actual gap at a checkpoint evaluates all $n$ terms in
\eqref{eq:gap} at the same current predictor. If the algorithm makes
$T$ updates and checks $m$ such certificates, the work beyond
initialization is $T$ coordinate solves plus $mn$ component gap
evaluations, with one additional data pass to cache norms if these
were not computed during initialization. A small computed gap
certifies the realized run by weak duality. A fixed iteration count
from \eqref{eq:work} gives the stated guarantee in expectation over
the coordinate draws.

\subsection*{A certificate for an average of recent iterates}
There is another use of the one-step gain bound when the solver can
choose its output. The comparison $G(\alpha^T)\leq M\Delta_T$ uses
only the improvement available at time $T$. Over a window of
iterations, all the improvements draw on the same remaining dual
error. Accounting for them together gives a smaller prefactor for
an averaged output.

Run $B$ updates and retain the states just before the next $m$ updates,
where $B\geq0$ and $m\geq1$ are deterministic integers. Define
\[
  \widehat\alpha=\frac1m\sum_{k=0}^{m-1}\alpha^{B+k},
  \qquad
  \widehat w=\frac1m\sum_{k=0}^{m-1}w^{B+k}=w(\widehat\alpha).
\]
The last identity follows from the linear recovery map in
\eqref{eq:dual}. The averaged coefficients are feasible by convexity
of each conjugate domain. The function $G(\alpha)=P(w(\alpha))-D(\alpha)$
is convex on this domain because $P$ is convex, $w(\cdot)$ is linear,
and $D$ is concave.
Jensen's inequality therefore bounds the gap of the returned pair
by the average gap of the states in the window. Taking expectations
in \eqref{eq:gain} and summing at $t=B,\ldots,B+m-1$ gives
\begin{align}
 \E G(\widehat\alpha)
 &\leq \frac1m\sum_{t=B}^{B+m-1}\E G(\alpha^t)
 \leq \frac{M}{m}\E\big[D(\alpha^{B+m})-D(\alpha^B)\big]
 \notag\\
 &\leq \frac{M}{m}(1-1/M)^B\Delta_0 .
 \label{eq:window}
\end{align}
The terminal dual value bounds the cumulative improvement even
though the terminal state itself is outside the average. For a target
$0<\tau<B_0$, choose $B=\lceil M\log(B_0/\tau)\rceil$ and
$m=\lceil M\rceil$. Equation~\eqref{eq:window} then gives
$\E G(\widehat\alpha)\leq\tau$ after $B+m$ coordinate solves.
The window costs about $M$ additional updates and removes the factor
$M$ inside the logarithm of \eqref{eq:work}. These two prescriptions
certify different predictors.

The averages can be formed without storing a sequence of coefficient
vectors. Start the accumulated output at $(\alpha^B,w^B)$. The
increment at iteration $B+k$ occurs in exactly $m-1-k$ of the
averaged states, since the first state containing it is the one
after that update. Hence
\[
 \widehat\alpha=\alpha^B+
   \sum_{k=0}^{m-1}\frac{m-1-k}{m}\,d_{B+k}e_{i_{B+k}} .
\]
Each term changes one slot in the accumulated coefficient vector.
For the accumulated predictor, add the same weight times
$d_{B+k}x_{i_{B+k}}/(\lambda n)$. This uses one extra coefficient
array and one extra predictor, and a sparse feature touches only its
nonzero positions. A full certificate check uses this accumulated
pair. Pairing $\widehat w$ with the final coefficient vector would
lose the identity used to evaluate the residual sum in \eqref{eq:gap}.

A solver that needs to return an actual iterate can instead draw
$J$ uniformly from $\{0,\ldots,m-1\}$, independently of all
coordinate choices. Conditional on the entire trajectory, the gap
at time $B+J$ has mean equal to the average on the first line of
\eqref{eq:window}. Thus the same expected bound holds for this random
output. Drawing $J$ before the window lets the solver save a single
matched coefficient vector and predictor at the selected step.
For either output rule, an observed certificate below the tolerance
has the same deterministic meaning given in Section~1.

\section{Recommended reading}

\paragraph{Variance-reduction methods.}
Basic guarantees \cite{ghadimi2013,gower2020,unifiedsgd2020}; gradient memories and control
variates \cite{sag2012,sdca2013,svrg2013,s2gd2013,saga2014,finito2014,proxsvrg2014}; sampling and acceleration \cite{catalyst2015,katyusha2016,svrgpp2016,katyushax2018,sagasampling2019,jacsketch2018,svrgsd2018,loopless2019,looplesssampling2021}; nonconvex and recursive
estimators \cite{reddi2016,allenzhu2016,natasha2017,sarah2017,isarah2018,scsg2017,spider2018,snvrg2018,spiderboost2019,proxsarah2020,zerosarah2021,page2021,nonconvexsampling2019}; momentum and adaptive schedules \cite{storm2019,hybrid2019,stormplus2021,superadam2021,metastorm2022,adaspider2022,jiang_adaptive2024,adasvrg2021,almosttune2020,adaptiveextra2022,alfpg2026};
second-order extensions \cite{ssrgd2019,natasha22018,svrc2019,svrcnewton2018}; lower bounds \cite{lower2023}.

\paragraph{Compositional optimization.}
Two-level  approximation \cite{scgd2014,asc2017,nasa2020,nearlyeasy2020}; finite-sum and recursive
estimators \cite{lian2017,compavg2018,civr2019,sarahcomp2019}; multilevel tracking \cite{nested2019,jiang_multilevel2022,levelindependent2020,jiang_revisiting2025};
coupled and partially observed blocks \cite{fccotheory2022,jiang_msvr2022,weakcomp2023,jiang_fcco2026,momentumcomp2025}; projection-free
methods \cite{vrfw2016,projectioncomp2022,jiang_projection2024,scgpp2019,jiang_projection2026}; statistical-model applications and federated
extensions \cite{jiang_models2023,fednest2022,jiang_models2026,localcomp2022}.

\paragraph{Sign-based optimization.}
Quantization, signSGD, majority voting, and error feedback \cite{qsgd2017,terngrad2017,signsgd2018,majority2019,errorfeedback2019};
variance-reduced sign updates and Lion \cite{jiang_sign2024,lion2023,jiang_lion2026}; compressed gradient
tracking \cite{diana2019,marina2021,jiang_distributed2026,ef212021,dasha2022}. Related distributed control-variate methods include
SCAFFOLD, FedPAGE, decentralized hybrid estimators, and ProxSkip \cite{scaffold2020,fedpage2021,hybriddecentral2021,proxskip2022}.

\paragraph{Minimax optimization.}
Finite-sum saddle-point methods, matrix games, and variance-reduced
extragradient \cite{saddle2016,matrixgames2019,svre2019,catalystminimax2020}; recursive, hybrid, adaptive, and decentralized
nonconvex minimax methods \cite{sreda2020,hybridminimax2020,adgda2023,dream2024}; a variational-inequality treatment \cite{vi2022}.


\end{document}